\documentclass[12pt,reqno]{amsart}
\usepackage{amsmath,amssymb,extarrows}
\usepackage{hyperref}
\usepackage{url}
\usepackage{tikz,enumerate}
\usepackage{diagbox}
\usepackage{appendix}
\usepackage{epic}
\usepackage{comment}
\usepackage{bm}
\usepackage{adjustbox}
\usepackage{booktabs}
\usepackage{array}

\usepackage{float} %support many floats

\usepackage{cite}
\usepackage{hyperref}
\usepackage{array}

\allowdisplaybreaks[4]

\newtheorem{theorem}{Theorem}

\newtheorem{lemma}[theorem]{Lemma}
\newtheorem{prop}[theorem]{Proposition}
\theoremstyle{definition}

\theoremstyle{remark}

\numberwithin{equation}{section}
\numberwithin{theorem}{section}
\numberwithin{defn}{section}
\newcommand{\F}{\mathbb F_2}
\DeclareMathOperator{\ord}{ord}
\begin{document}
\title[New lower bounds for the parity of multipartitions]
 {New lower bounds for the parity of multipartitions}

\author{Liuquan Wang}
\address{School of Mathematics and Statistics, Wuhan University, Wuhan 430072, Hubei, People's Republic of China}
\email{wanglq@whu.edu.cn; mathlqwang@163.com}



\date{December 21, 2026}
%\dedicatory{}
%\thanks{}

\begin{abstract}
Let $p_k(n)$ count the $k$-multipartitions of $n$. For each fixed $k\ge1$, we prove that the numbers of even and odd values of $p_k(n)$ for $0\le n<X$ are both $\gg_k X^{4/5}/\log X$. For ordinary partitions this raises the exponent from $3/4$ to $4/5$. Let $d$ be the largest power of two dividing $k$. In every residue class modulo $t$ containing a multiple of $d$, both counts are $\gg_k X^{4/5}/(t^{9/5}\log X)$ uniformly for powers of two $t\le\delta_k X^{1/6}$, where $\delta_k>0$ depends only on $k$. The key estimate concerns polynomials in $1/\eta(24z)$ over $\mathbb F_2$ where $\eta(z)$ is the Dedekind eta function. A norm argument in a cyclic extension bounds the sum of the least exponents in specified residue classes independently of the degree. This allows a single pair of primes to yield many values of both parities in each progression.
\end{abstract}

\maketitle

\section{Introduction}\label{sec-intro}
A $k$-multipartition of $n$ is an ordered $k$-tuple of partitions
whose sizes sum to $n$. Empty partitions are allowed.
Let $p_k(n)$ be the number of such tuples, so that $p_k(0)=1$
and $p_1(n)=p(n)$ is the ordinary partition function. Then
\begin{equation}\label{eq-gen}
 \sum_{n\ge0}p_k(n)q^n=(q;q)_\infty^{-k}.
\end{equation}
Here and throughout we assume $|q|<1$ in analytic identities and use the standard $q$-series notation 
$$(a;q)_\infty:=\prod_{j\ge0}(1-aq^j).$$ 

The distribution of the parities of $p_k(n)$ remains mysterious. For $X>0$ and $i\in\{0,1\}$, we denote
\begin{align*}
 N_{i,k}(X):=\#\{n\in\mathbb{Z}:0\le n<X,\ p_k(n)\equiv i\pmod2\}.
\end{align*}
In particular, we write $N_i(X)=N_{i,1}(X)$ for ordinary partitions. MacMahon \cite{MacMahon} tabulated the parity of $p(n)$ for $n\leq 1000$. The Parkin--Shanks conjecture \cite{Parkin-Shanks} predicts that $N_0(X)\sim N_1(X)\sim X/2$.
Judge, Keith, and Zanello \cite[Conjecture~1]{JKZ} conjectured
the same equidistribution for $p_k(n)$ for every odd $k$.
To see what this predicts for general $k$, write $k=du$, where
$u$ is odd and $d$ is a power of two. By \eqref{eq-gen} and the
Frobenius map in characteristic two, we have
\begin{equation}\label{eq-frob}
 \sum_{n\ge0}p_k(n)q^n
 \equiv (q^d;q^d)_\infty^{-u}
 =\sum_{m\ge0}p_u(m)q^{dm}\pmod2.
\end{equation}
Thus $p_k(n)$ is even when $d\nmid n$, and
$p_k(dm)\equiv p_u(m)\pmod2$. The predicted density of odd
values is therefore $1/(2d)$.

For ordinary partitions, Kolberg \cite{Kolberg} proved that each parity occurs infinitely often without evaluating any partition numbers. Recently, Ono \cite{Ono2026} constructed two strictly increasing sequences $a_n$ and $b_n$ such that every $p(a_n)$ is odd and every $p(b_n)$ is even. Much work has been devoted to improving lower bounds for $N_i(X)$ ($i=0,1$) after the first quantitative result due to Mirsky \cite{Mirsky}: for sufficiently large $X$,
\begin{align}
\min\{N_{0}(X),N_{1}(X)\}\geq \frac{\log\log X}{2\log 2}.
\end{align}
Nicolas, Ruzsa, and
S\'ark\"ozy \cite{NRS} proved, for every fixed $\varepsilon>0$,
\begin{align*}
 N_0(X)\gg\sqrt X,\quad
 N_1(X)\gg_\varepsilon\sqrt X
 \exp\left(-(\log 2+\varepsilon)\frac{\log X}{\log\log X}\right).
\end{align*}
Here and below subscripts on $\gg$ indicate parameters on which the implied constant and the threshold for $X$ may depend. Bella\"iche and Nicolas \cite{BN} obtained
\begin{align*}
 N_0(X)\gg\sqrt X\log\log X,\quad
 N_1(X)\gg \frac{\sqrt X}{(\log X)^{7/8}}.
\end{align*}
Bella\"iche, Green, and Soundararajan \cite{BGS} subsequently proved
\begin{align}\label{eq-BGS}
N_1(X)\gg \frac{\sqrt X}{\log\log X}.
\end{align}
Based on the work of Ono and Swaminathan, Zheng
\cite[Appendix~A]{OS} proved that
\begin{align*}
 \liminf_{X\to\infty}\frac{N_1(X)}{\sqrt X}
 \ge \frac{243}{64\sqrt6\,\pi^5}.
\end{align*}
More recently, the author \cite[Theorem~1.1]{Wang} improved the lower bounds for both parities of $p(n)$ simultaneously:
\begin{equation}\label{eq-main}
 \min_{i\in\{0,1\}}N_i(X)\gg\frac{X^{3/4}}{\log X\log\log X}.
\end{equation}
For more related works, see \cite{Ahlgren,BYZ,Nicolas,NS,Ono1996,Ono2010}. 

Relations among the densities of odd values of multipartition functions, when these densities exist, were studied in works of Judge--Keith-- Zanello \cite{JKZ}, Judge--Zanello \cite{JZ} and Chen \cite{Chen2021}. Zanello \cite{Zanello} observed that the bound \eqref{eq-BGS} of Bella\"iche, Green, and Soundararajan extends to $N_{1,k}(X)\gg_k\sqrt X/\log\log X$.

We obtain a simultaneous lower bound for the two parities of $p_k(n)$.

\begin{theorem}\label{thm-main}
Fix a positive integer $k$ and write $k=du$ with $u$ odd and $d$
a power of two. Then
\begin{equation}\label{eq-parities}
 \min_{i\in\{0,1\}}
 \#\{n\in\mathbb{Z}:0\le n<X,\ d\mid n,\ p_k(n)\equiv i\pmod2\}
 \gg_k\frac{X^{4/5}}{\log X}.
\end{equation}
In particular, we have
\begin{align}\label{eq-N-bound}
\min_{i\in\{0,1\}} N_{i,k}(X)\gg_k \frac{X^{4/5}}{\log X}.
\end{align}
If $k$ is even, there exists $c_k>0$ such that for all sufficiently
large $X$,
\begin{equation}\label{eq-even}
 N_{0,k}(X)\ge \left(1-\frac1d\right)X+c_k\frac{X^{4/5}}{\log X}.
\end{equation}
\end{theorem}

For $k=1$, the lower bound in \eqref{eq-parities} improves on
\eqref{eq-main} by a factor of $X^{1/20}\log\log X$.
For even $k$, the second term in \eqref{eq-even} gives a lower bound for the contribution from multiples of $d$. In particular, $N_{0,k}(X)\asymp X$ in this case.

Theorem~\ref{thm-dyadic} is uniform in the residue class and allows
the modulus to grow with $X$. For a power of two $t$ (including $1$) and $a\in\mathbb{Z}$, write
\begin{align*}
 N_{i,k}(X;a,t)=
 \#\{0\le n<X:n\equiv a\pmod t,\ p_k(n)\equiv i\pmod2\}.
\end{align*}
The progression $a+t\mathbb Z$ meets $d\mathbb Z$ if and only if $\gcd(d,t)\mid a$. Otherwise $p_k(n)$ is even throughout the progression for $n\geq 0$.

\begin{theorem}\label{thm-dyadic}
Fix a positive integer $k=du$, where $d$ is a power of two
and $u$ is odd. Set
\begin{align*}
 \delta_k=\frac{1}{4(64u^2+1)d^{1/6}}.
\end{align*}
Then, for all sufficiently large $X$,
\begin{equation}\label{eq-dyadic}
 \min_{i\in\{0,1\}}N_{i,k}(X;a,t)
 \gg_k \frac{X^{4/5}}{t^{9/5}\log X}
\end{equation}
uniformly for powers of two $t\le\delta_k X^{1/6}$ and integers
$a$ satisfying $\gcd(d,t)\mid a$.
\end{theorem}

We briefly outline the proof of Theorem~\ref{thm-dyadic}.
By \eqref{eq-frob}, it suffices to consider odd $k$.
The proof of \eqref{eq-main} in \cite{Wang} associates
at least one index of a prescribed parity to each selected
prime pair and then estimates the multiplicity of these
indices. The main idea here is to obtain many values of
both parities in every prescribed residue class from
each prime pair.

Write $q=e^{2\pi iz}$ with $\operatorname{Im}z>0$ and
$\eta(z)=q^{1/24}(q;q)_\infty$. Then
\[
 M:=1/\eta(24z)=q^{-1}(q^{24};q^{24})_\infty^{-1},
 \qquad M^k=\sum_{n\ge0}p_k(n)q^{24n-k}.
\]
For suitable primes $p<r$ congruent modulo $24t$,
Hecke operators allow us to encode the differences
between the parities of
$p_k((pm+k)/24)$ and $p_k((rm+k)/24)$
as coefficients of a polynomial $f$ in $M$ over
$\F=\mathbb Z/2\mathbb Z$.
The key ingredient is Lemma~\ref{lem-order}, which
bounds the sum of the least exponents occurring in
certain residue classes modulo a power of two $B$
by $O(B^3)$, independently of the degree of $f$.
To establish this bound, we construct a cyclic extension
in which the corresponding subseries are Galois
conjugates and estimate their norm.

For primes of size $B^3$, this estimate enables us
to find $\gg B/t$ integers $m\ll_k tB^2$ for which
the two indices lie in the prescribed residue class
and the corresponding values have opposite parities.
Combining this with the prime number theorem, we obtain
$\gg B^4/(t\log B)$ distinct indices for each parity,
all of size $O_k(tB^5)$. Choosing
$B\asymp_k(X/t)^{1/5}$ gives \eqref{eq-dyadic}.

\section{Preliminaries}\label{sec-prelim}
\subsection{Action of Hecke operators on powers of the generating function}

We use $[q^n]f$ for the coefficient of $q^n$ in a Laurent series $f$.
Congruences of series are understood coefficientwise.

For $f=\sum_n a_nq^n$ and a prime $p$ we define the weight-zero Hecke operators
\begin{align*}
T_p f:=p^{-1}V_p f+U_p f \quad \text{where} \quad  U_pf=\sum_n a_{pn}q^n,\quad V_pf=f(q^p).
\end{align*}
Recall the weight-four Eisenstein series
$E_4(z)=1+240\sum_{n\ge1}\sigma_3(n)q^n$, where
$\sigma_3(n)=\sum_{d\mid n}d^3$.

We use the same letter for a series over $\mathbb{Z}$ and its reduction in $\F((q))$. The following lemma extends the polynomiality assertion in \cite[Lemma~2.3]{Wang} from $M$ to all its positive powers.

\begin{lemma}\label{lem-hecke}
For every prime $p>3$ and integer $k\geq 1$,
$(U_p+V_p)M^k\in\F[M]$.
\end{lemma}
\begin{proof}
As in \cite[Section~2]{Wang}, set
\begin{align*}
 H(z)=\frac{E_4(3z)}{\eta(3z)^8}
     =q^{-1}\frac{E_4(3z)}{(q^3;q^3)_\infty^8}
     \equiv M(q)\pmod2.
\end{align*}
Let $P_d(X)$ be the $d$-th Faber polynomial of $H$, which is the unique monic polynomial in $\mathbb{Z}[X]$ such that $P_d(H)=q^{-d}+O(q)$.  We denote $F_d(z)=P_d(H(z))$. We claim that
\begin{equation}\label{eq-faber-prime}
 (V_p+pU_p)F_d=F_{pd}+
 \begin{cases}pF_{d/p},& p\mid d,\\0,&p\nmid d.\end{cases}
\end{equation}
Indeed, $V_p$ sends the only negative term of $F_d$ to $q^{-pd}$. The term contributes to $U_pF_d$ exactly when $p\mid d$, in which case it gives $q^{-d/p}$. The difference $R$ of the two sides is therefore $O(q)$ at infinity.

Let $Wz=-1/(9z)$ and $\zeta=e^{2\pi i/3}$. By
\cite[Lemma~2.2 and (2.18)]{Wang}, $H$ is holomorphic in the upper half-plane, is invariant under $\Gamma_0(9)$ and $W$,
and satisfies $H(z+1/3)=\zeta^{-1}H(z)$.
By the defining expansion,  $\zeta^dP_d(\zeta^{-1}X)$ is another
monic polynomial with the same normalization. Hence $F_d(z+1/3) =\zeta^{-d}F_d(z)$. All exponents of $F_d$ are consequently
$-d\bmod3$. Since $p^2\equiv1\pmod3$, those on both sides of \eqref{eq-faber-prime} are $-pd\bmod3$. Hence
\begin{align*}
R(z+1/3)=\zeta^{-pd}R(z).
\end{align*}

Inversion by $W$ fixes the right side of \eqref{eq-faber-prime}. Since $T_p$ commutes with $W$ \cite[Proposition 2.21]{Ono-book}, we see that the left side of \eqref{eq-faber-prime} is also fixed by $W$. Hence we have $R(Wz)=R(z)$.

Thus the holomorphic function $S(w)=R(w/3)^3$ on the upper half-plane is invariant under $w\mapsto w+1$ and $w\mapsto-1/w$. Since $S(w)=O(e^{2\pi iw})$ at infinity, it extends to a holomorphic
function on the compact modular curve $X(1)$ and vanishes at its cusp. Hence $S=0$, which proves \eqref{eq-faber-prime}.

Finally, $1,P_1(X),\ldots,P_k(X)$ form an integral basis for the polynomials of degree at most $k$, because they are monic of
successive degrees. Expand $X^k$ in this basis and substitute
$X=H$. From \eqref{eq-faber-prime} and the identity $(V_p+pU_p)1=p+1$, we deduce that $(V_p+pU_p)H^k\in\mathbb Z[H]$. Reducing coefficients modulo
two proves the lemma.
\end{proof}

\subsection{First exponents in residue classes}
From now on we work in $\F((q))$ unless otherwise indicated. For a power of two $B$, the \emph{section} of a Laurent series
$g=\sum_n a_nq^n$ in the class $b\bmod B$ is defined as
\begin{align*}
 \mathcal{P}_b^{(B)}g:=\sum_{n\equiv b\ (B)}a_nq^n.
\end{align*}
If $g\neq 0$, write $\ord_q g$ for the least exponent with nonzero
coefficient. In particular, $\ord_q M=-1$.

\begin{lemma}\label{lem-order}
Let $B\geq 16$ be a power of two and $f\in\F[M]$. If $\mathcal{P}_s^{(B)}f\ne0$
for some odd $s$, then $\mathcal{P}_b^{(B)}f\neq 0$ for every $b\equiv s\pmod{8}$, and
\begin{equation}\label{eq-budget}
 \sum_{\substack{b\bmod B\\ b\equiv s\ (8)}}\ord_q(\mathcal{P}_b^{(B)}f)
 \leq \frac{B^3}{64}-\frac{B^2}{8}.
\end{equation}
\end{lemma}

The point of \eqref{eq-budget} is that the bound is independent
of $\deg_M f$. Put $N=B/8$. We will show that the $N$ sections
in \eqref{eq-budget} are conjugate over $\F(M)$. After multiplying each section by $M^H$ with $H=B^2/8-B$, their product $Q$ is a nonzero polynomial in $M$. As $\ord_q M=-1$, we obtain $\ord_q Q=-\deg_M Q\le0$. Undoing the scaling gives the bound $NH$.

We denote
$$D=M^{-1}=q(q^{24};q^{24})_\infty, \quad \text{and} \quad T=D^3.$$
Jacobi's identity \cite[Chapter~2]{Andrews-book} gives
\begin{align}\label{eq-Jacobi}
(q;q)_\infty^3=\sum_{r\geq 0}(-1)^r(2r+1)q^{r(r+1)/2}.
\end{align}
Replacing $q$ by $q^{24}$ in \eqref{eq-Jacobi}, multiplying by $q^3$, and reducing modulo two gives
\begin{align*}
 T\equiv \sum_{\substack{n>0\\ n\ \mathrm{odd}}}q^{3n^2} \pmod{2}.
\end{align*}
For $a\in\mathbb{Z}$ and a power of two $m\ge2$, set
\begin{align*}
 \theta_{a,m}:=\sum_{\substack{n\in\mathbb{Z}\\n\equiv a\bmod m}}q^{3n^2}.
\end{align*}
Thus $\theta_{-a,m}=\theta_{a,m}$ and $\theta_{1,4}=T$.
For odd $a$ and $m\ge4$, $\theta_{a,m}\ne0$ since
$a\not\equiv -a\pmod m$.

\begin{lemma}\label{lem-theta-id}
For every power of two $m\ge4$ and all odd integers $a,b$, we have
\begin{align}
 \theta_{a,2m}+\theta_{a+m,2m}&=\theta_{a,m},\label{theta-1}\\
 \theta_{a,2m}\theta_{a+m,2m}&=T^{m^2/2}\theta_{a+m/2,m}^{2} \pmod{2},\label{theta-2}\\
 \theta_{a,2m}\theta_{b,2m}+\theta_{a+m,2m}\theta_{b+m,2m}
 &=\theta_{(a+b)/2,m}^{2}\theta_{(a-b)/2,m}^{2} \pmod{2}.\label{theta-3}
\end{align}
\end{lemma}
\begin{proof}
Since $n\equiv a$ (mod $m$) is equivalent to $n\equiv a$ or $a+m$ (mod $2m$), we obtain \eqref{theta-1}.

For \eqref{theta-2}, take $x\equiv a$ and $y\equiv a+m\pmod{2m}$ and put
$u=(x+y)/2$, $v=(x-y)/2$. Then $u\equiv a+m/2\pmod m$ and $v$ is an
odd multiple of $m/2$. Conversely, for each such $u$ and each positive
odd multiple $|v|$ of $m/2$, exactly one choice of sign gives
$x=u+v\equiv a\pmod{2m}$. The other sign interchanges $x$ and $y$.
Since $3x^2+3y^2=6u^2+6v^2$, the sum over $u$ gives
$\theta_{a+m/2,m}^2$, while the sum over $|v|$ gives
\begin{align*}
 \sum_{\substack{t>0\\t\ \mathrm{odd}}}q^{6(mt/2)^2}
 =T^{m^2/2} \pmod{2},
\end{align*}
where we used the fact that $m^2/2$ is a power of two.

For \eqref{theta-3}, the same substitution gives
$u\equiv(a+b)/2$ and $v\equiv(a-b)/2\pmod m$. Conversely, the
corresponding pair $(u+v,u-v)$ is congruent modulo $2m$ either to
$(a,b)$ or to $(a+m,b+m)$. This proves \eqref{theta-3}.
\end{proof}

Set $K=\F(D)$ and $K_m=K(\theta_{a,m}:a\text{ odd})$ for powers
of two $m\ge4$. The powers of $D$ have distinct $q$-orders, so
$D$ is transcendental over $\F$. We have $K_4=K$ and
$K_m\subseteq K_{2m}$ by \eqref{theta-1}. For even indices,
$\theta_{2c,m}=\theta_{c,m/2}^4$ when $m\ge4$. Pairing $n$ with
$-n$ gives $\theta_{0,2}=1$ and $\theta_{1,2}=0$. It follows by
induction that $\theta_{a,m}\in K_m$ for all $a$.

\begin{lemma}\label{lem-cyclic}
For each power of two $m\ge4$, the extension $K_m/K$ is cyclic of
degree $m/4$. Its Galois group has a generator $\sigma_m$ such that
\begin{align*}
 \sigma_m(\theta_{a,m})=\theta_{3a,m}\quad(a\in\mathbb{Z}),
 \quad \sigma_{2m}|_{K_m}=\sigma_m.
\end{align*}
\end{lemma}

\begin{proof}
Write $\alpha_a=\theta_{a,m}$ and $\beta_a=\theta_{a,2m}$.
For odd $a,b$, substituting $\beta_{a+m}=\alpha_a+\beta_a$
and $\beta_{b+m}=\alpha_b+\beta_b$ into \eqref{theta-3} gives
\begin{equation}\label{eq-linear}
 \alpha_a \beta_b+\alpha_b \beta_a
 =\alpha_a\alpha_b+\theta_{(a+b)/2,m}^{\,2}\theta_{(a-b)/2,m}^{\,2}.
\end{equation}
Since $\alpha_1\ne0$, taking $a=1$ expresses every $\beta_b$ for odd $b$
in terms of $\beta_1$ and elements of $K_m$. Thus $K_{2m}=K_m(\beta_1)$.
By \eqref{theta-1} and \eqref{theta-2}, $\beta_a$ and $\beta_{a+m}$ are the roots of
\begin{equation}\label{eq-quadratic}
 X^2+\alpha_a X+T^{m^2/2}\alpha_{a+m/2}^{\,2}=0 .
\end{equation}
In particular, each step has degree at most two.

The assertion for $m=4$ follows from $\theta_{-a,4}=\theta_{a,4}$.
For the step from $4$ to $8$,
$x=\theta_{1,8}/T$ satisfies $x^2+x=T^8$ by \eqref{eq-quadratic}.
Then $y=x+T^4+T^2+T$ satisfies $y^2+y=T=D^3$. This equation has
no solution in $K$. Indeed, if a rational function $h(D)$ has a pole
at infinity of order $d>0$, then $h^2+h$ has pole order $2d$ there.
Otherwise $h^2+h$ is regular there. Neither case gives pole order $3$.
Thus $K_8/K$ is quadratic, and its nontrivial automorphism interchanges
$\theta_{1,8}$ and $\theta_{5,8}=\theta_{3,8}$.
The claimed action on the even indices follows from
$\theta_{2c,8}=\theta_{c,4}^4$.

Suppose the assertion holds for $m\geq 8$, and put $e=m/4$.
Let $\tau$ be an embedding of $K_m(\beta_1)$ into an algebraic closure of $K$ extending $\sigma_m$. Such an embedding exists by choosing a root of the transformed minimal polynomial of $\beta_1$. Applying $\sigma_m$ to the coefficients in \eqref{eq-quadratic} for $a=1$ gives the quadratic for $a=3$, because $3(1+m/2)\equiv3+m/2\pmod m$.
Consequently $\tau(\beta_1)=\beta_u$ with $u=3$ or $3+m$.
For every odd $b$ we then have
\begin{equation}\label{eq-lift}
 \tau(\beta_b)=\beta_{ub}.
\end{equation}
To see why the image of $\beta_1$ determines all the others, apply $\tau$
to \eqref{eq-linear} with $a=1$. By induction, the action on each index at level $m$ is multiplication by
$u\equiv3\pmod m$. Since $u(1\pm b)/2=(u\pm ub)/2$, the resulting
right side is also the right side of \eqref{eq-linear} for $(u,ub)$.
Equating the two left sides gives
\begin{align*}
 \alpha_u\,\tau(\beta_b)+\alpha_{ub}\beta_u
   =\alpha_u \beta_{ub}+\alpha_{ub}\beta_u.
\end{align*}
Cancelling the common term and dividing by $\alpha_u\ne0$ proves
\eqref{eq-lift}. Thus $\tau$ permutes the generators of $K_{2m}$ and
is an automorphism of that field.

For either possible $u$,
\begin{align*}
 u^e\equiv1+m\pmod{2m}.
\end{align*}
For $u=3$ this follows by successive squaring, starting with
$3^2\equiv1+8\pmod{16}$. For $u=3+m$ the same congruence follows
by the binomial theorem, since $e$ is even. Hence
$\tau^e(\beta_1)=\beta_{1+m}\ne \beta_1$. The coefficient of $q^3$ distinguishes
these two series. On $K_m$, however, $\tau^e$ is the identity.
It follows that $[K_{2m}:K_m]=2$.

Since $\beta_1$ has degree two over $K_m$, either root of the transformed
quadratic may be chosen as its image. Choose the lift taking $\beta_1$
to $\beta_3$. By \eqref{eq-lift} this lift multiplies every odd index by $3$.
Its order is a multiple of $e$, exceeds $e$, and is at most
$[K_{2m}:K]=2e$. Its powers therefore give $2e$ distinct
$K$-automorphisms. Hence the extension is Galois with cyclic
Galois group. For even indices the same action follows from
$\theta_{2c,2m}=\theta_{c,m}^{\,4}$ and the induction hypothesis.
\end{proof}

\begin{lemma}\label{lem-scaled-sections}
Let $B\geq 16$ be a power of two, put $N=B/8$ and $H=B^2/8-B$,
and write $R=\F[M]$, $L=K_{B/2}$ and $\sigma=\sigma_{B/2}$.
For every $f\in R$ and $b\bmod B$, the scaled section
\begin{align*}
 G_b=M^H \mathcal{P}_b^{(B)}f
\end{align*}
belongs to $L$ and is integral over $R$. Moreover,
$\sigma(G_b)=G_{9b}$.
\end{lemma}

\begin{proof}
We first treat the theta series $T$. For each power of two $C\mid B$
with $C\geq 8$, its nonzero sections modulo $C$ are
\begin{equation}\label{eq-sections}
 \mathcal{P}_{3a^2}^{(C)}T=\theta_{a,C/2}\quad(a\ \text{odd}).
\end{equation}
Indeed, for odd $n,a$, the product $(n-a)(n+a)$ is divisible
by $C$ precisely when $n\equiv\pm a\pmod{C/2}$, since one of
the two factors is $2\bmod4$. For each positive $n$ satisfying
this congruence, exactly one of $n,-n$ is $a\bmod C/2$. This
proves \eqref{eq-sections}. By Lemma~\ref{lem-cyclic}, $\sigma$
restricts to $\sigma_{C/2}$ on $K_{C/2}$, so it sends
$\theta_{a,C/2}$ to $\theta_{3a,C/2}$.
Multiplication by $9$ also permutes the classes in which the
section vanishes, since multiplication by $3$ permutes the odd
classes modulo $C/2$. Thus all $C$-sections of $T$ lie in $L$,
and $\sigma(\mathcal{P}_c^{(C)}T)=\mathcal{P}_{9c}^{(C)}T$.

We next determine a power of $M$ that makes these sections integral over $R$. An element is integral over $R$ if it satisfies a monic polynomial over $R$. Such elements form a ring, and a root of a monic polynomial whose coefficients are integral over $R$ is itself integral over $R$ \cite[Corollaries 5.4 and 5.5]{Atiyah-MacDonald}. For odd $a$ and a power of two $m\geq 4$, we claim that
\begin{equation}\label{eq-weight}
 Z_{a,m}=M^{m^2/4}\theta_{a,m}\quad\text{is integral over }R.
\end{equation}
For $m=4$ this is $M^4T=M$. For the induction step, substitute
$\theta_{a,m}=M^{-m^2/4}Z_{a,m}$ and $T=M^{-3}$ into
\eqref{eq-quadratic} for the root $\theta_{a,2m}$. Multiplying by
$M^{2m^2}$ gives
\begin{align*}
 Z_{a,2m}^2+M^{3m^2/4}Z_{a,m}Z_{a,2m}
            +Z_{a+m/2,m}^{\,2}=0 .
\end{align*}
Its coefficients are integral over $R$ by induction, proving
\eqref{eq-weight}. Taking $m=C/2$ in that bound and using
\eqref{eq-sections}, we find that $M^{C^2/16}\mathcal{P}_c^{(C)}T$ is integral
over $R$ for every $c$.

Now consider $T^j$ with $0\le j<N=2^r$. The binary expansion of
$j$ expresses $T^j$ as a product of distinct factors $T^{2^\ell}$,
$0\le\ell<r$. For $C=B/2^\ell\geq 16$, we have
\begin{align*}
\mathcal{P}_{2^\ell c}^{(B)}(T^{2^\ell})=(\mathcal{P}_c^{(C)}T)^{2^\ell},
\end{align*}
and all other $B$-sections of this factor vanish. Its sections
therefore lie in $L$, are permuted by $b\mapsto9b$ under $\sigma$,
and become integral after multiplication by $M^{2^\ell C^2/16}$.
A section of a product is a sum of products of sections whose indices
add to the required residue. Multiplication by $9$ sends the tuples
with sum $b$ bijectively to those with sum $9b$. Hence
$\sigma(\mathcal{P}_b^{(B)}T^j)=\mathcal{P}_{9b}^{(B)}T^j$. The powers of $M$ needed
for integrality add, and allowing every binary digit gives
\begin{equation}\label{eq-H}
 H=\sum_{\ell=0}^{r-1}2^\ell\frac{(B/2^\ell)^2}{16}
   =\frac{B^2}{8}\left(1-\frac1N\right)=\frac{B^2}{8}-B.
\end{equation}
Unused digits supply extra powers of $M\in R$, so
$M^H \mathcal{P}_b^{(B)}T^j$ is integral for every $j<N$, including $j=0$.

Finally, consider a monomial $M^i$ of $f$. Choose the unique
$0\le j<N$ such that $t=i+3j$ is divisible by $N$, which is
possible since $3$ is invertible modulo $N$. Then $M^i=M^tT^j$.
Since $M^N=q^{-N}(q^{24N};q^{24N})_\infty^{-1}$ and $24N=3B$,
every exponent of $M^t$ is $-t\bmod B$. It follows that
\begin{equation}\label{eq-monomial}
 \mathcal{P}_b^{(B)}M^i=M^t\mathcal{P}_{b+t}^{(B)}T^j .
\end{equation}
Here $M^t\in R$ is fixed by $\sigma$, and
$9(b+t)\equiv9b+t\pmod B$ because $B\mid8t$. Thus
\eqref{eq-monomial} gives both conclusions for $M^i$.
Adding the monomials gives the result for $f$.
\end{proof}

\begin{proof}[Proof of Lemma~\ref{lem-order}]
Use the notation of Lemma~\ref{lem-scaled-sections}.
Modulo $B$, the powers of $9$ run through all $N=B/8$ classes
congruent to $1\bmod8$. Indeed, the exact power of two
dividing $9^{2^j}-1$ is $2^{j+3}$ for $j\geq 0$, by induction
using $9^{2^j}+1\equiv2\pmod8$. As $s$ is odd, its orbit consists
of all $b\equiv s\pmod8$. The sections $G_b$ in this orbit
are conjugates of $G_s\ne0$, so each is nonzero. Their product
\begin{equation}\label{eq-norm}
 Q=\prod_{\substack{b\bmod B\\ b\equiv s\ (8)}} G_b
   =\operatorname{N}_{L/K}(G_s)
\end{equation}
is integral over $R$ and fixed by $\sigma$. Since $\sigma$
generates $\operatorname{Gal}(L/K)$, we have $Q\in K=\F(M)$
\cite[Theorem 3.10]{Milne-ft}. Thus $Q$ is a nonzero polynomial in
$M$. Indeed, if a reduced fraction $A/C$ satisfies a monic equation
of degree $h$ over $\F[M]$, clearing denominators gives $C\mid A^h$,
so $C$ is constant.

Since $\ord_q M=-1$, the leading term of $Q$ in $M$ gives
$\ord_q Q=-\deg_M Q$. Adding the orders of its $N$ factors yields
\begin{align*}
 \sum_{\substack{b\bmod B\\b\equiv s\ (8)}}\ord_q(\mathcal{P}_b^{(B)}f)
 =NH-\deg_M Q\le NH=\frac{B^3}{64}-\frac{B^2}{8}.
\end{align*}
This proves the desired assertion.
\end{proof}

\section{Parity in progressions modulo powers of two}\label{sec-rows}

Fix an odd positive integer $k$. Let $t$ and $B$ be powers of two and 
\begin{align*}
 A=64k^2+1,\quad Y=B^3,\quad Z=AtB^2.
\end{align*}
Assume that $B>2At$, so that $8t\mid B$, $B\ge64kt$, and $Z<Y/2$.

For each prime $Z<p\le Y$, we call an integer $m$ with $1\le m\le Z$ an \emph{admissible column} for $p$ if $24\mid pm+k$. Since $p^2\equiv1\pmod{24}$, this condition
is equivalent to
\begin{align*}
 m\equiv-kp\pmod{24}.
\end{align*}
For each such prime $p$, we define a row whose entry in column $m$ is
\begin{equation}\label{eq-row}
 a_p(m)=p_k\!\left(\frac{pm+k}{24}\right)\bmod2,
\end{equation}
indexed by the admissible columns for $p$.
In particular, primes in the same residue class modulo $24$ have the same admissible columns.

\begin{prop}\label{prop-pairs}
Let $Z<p<r\le Y$ be primes with $p\equiv r\pmod{24t}$.
For every integer $a$, at least $B/(16t)$ common columns $m$
satisfy both
\begin{align*}
 a_p(m)\ne a_r(m)
 \quad\text{and}\quad
 \frac{pm+k}{24}\equiv\frac{rm+k}{24}\equiv a\pmod t.
\end{align*}
\end{prop}

\begin{proof}
Set $H_p=(U_p+V_p)M^k$ and $f=H_p+H_r$, where $H_r$ is defined
in the same way. Lemma~\ref{lem-hecke} gives $f\in\F[M]$.
The exponents in $M^k$ are congruent to $-k\bmod24$. Multiplying
or dividing an exponent by $p$, when the quotient is integral,
sends it to the class $-kp\bmod24$, since $p^{-1}\equiv p\bmod24$.
The same holds for $r$. Thus every positive exponent of $f$ up
to $Z$ is an admissible column. In this range the $V_p$- and
$V_r$-terms have zero coefficients, since $Z<p<r$.
Reading the two $U$-terms gives, at each common column,
\begin{equation}\label{eq-comparison}
 [q^m]f=a_p(m)+a_r(m) \pmod{2}.
\end{equation}

The negative exponents of $M^k$ lie in $[-k,-1]$. Since
$k<Z<p<r$, neither $U$-term contributes a negative exponent.
The two $V$-terms together contribute at most $2k$ negative
exponents, each of absolute value at most $kY$.
The least exponent, $-rk$, occurs only in $V_r M^k$ and has
coefficient one. Put $s=-rk$ and consider the orbit
\begin{align*}
 \mathcal O=\{b\bmod B:b\equiv s\pmod8\}
\end{align*}
of $s\bmod B$ under multiplication by $9$. Since $s$ is odd
and $\mathcal{P}_s^{(B)}f\ne0$, Lemma~\ref{lem-order} shows that
the first exponents
\begin{align*}
 e_b=\ord_q(\mathcal{P}_b^{(B)}f),\quad b\in\mathcal O,
\end{align*}
are well defined and satisfy
\begin{align*}
 \sum_{b\in\mathcal O}e_b<\frac{B^3}{64}.
\end{align*}
Moreover, they are distinct since $e_b\equiv b\pmod B$. 
Discarding the negative terms increases this sum by at most
$2k\cdot kY=2k^2Y$. Hence
\begin{align*}
 \#\{b:e_b>Z\}
 \le \frac1Z\sum_{e_b>0}e_b
 <\frac{1}{Z}\Big(\frac{1}{64}B^3+2k^2Y\Big)
 =\frac{2k^2+1/64}{64k^2+1}\,\frac Bt
 <\frac{B}{32t}.
\end{align*}
All $e_b$ are odd, and at most $2k\le B/(32t)$ are negative.

Let
\begin{align*}
 \mathcal S=\{b\bmod B:
 b\equiv p^{-1}(24a-k)\pmod{8t}\}.
\end{align*}
Since $8t\mid B$, we have $|\mathcal S|=B/(8t)$.
Moreover, for every $b\in\mathcal S$,
\begin{align*}
 b\equiv -p^{-1}k\equiv -pk
 \equiv -rk\pmod8,
\end{align*}
so $\mathcal S$ is contained in the orbit $\mathcal{O}$ considered above.

Since all the $e_b$ are odd, the preceding estimates give
\begin{align*}
\begin{aligned}
 \#\{b\in\mathcal S:1\le e_b\le Z\}
 &\ge |\mathcal S|
     -\#\{b\in\mathcal O:e_b<0\}
     -\#\{b\in\mathcal O:e_b>Z\}\\
 &\ge \frac{B}{8t}-\frac{B}{32t}
              -\frac{B}{32t}
 =\frac{B}{16t}.
\end{aligned}
\end{align*}

For each such class, $m=e_b$ is an admissible column, and
\eqref{eq-comparison} gives $a_p(m)\ne a_r(m)$.
We have $3\mid pm+k$ since $m$ is admissible for $p$ and $8t\mid pm+k-24a$ since $b\in \mathcal{S}$. Since $\gcd(3,8t)=1$, it follows that
$24t\mid pm+k-24a$. The same holds for $r$ in place of $p$
because $p\equiv r\pmod{24t}$.
\end{proof}

\begin{proof}[Proof of Theorem~\ref{thm-dyadic}]
We proceed in two steps. 

(1) First suppose $k$ is odd and $t\le X^{1/6}/(4A)$.
Take the largest power of two $B$ for which $AtB^5\le X$.
Then
\begin{align*}
 B>\tfrac12(X/(At))^{1/5}\ge 2^{7/5}At>2At,
\end{align*}
so Proposition~\ref{prop-pairs} applies. By the prime number theorem, the interval $(Y/2,Y]$
contains $\gg {Y}/{\log Y}$ primes, all exceeding $Z$ since $Z<Y/2$. We pair these primes within each reduced residue class modulo $24t$, leaving at most one prime unpaired in each class. Since $t$ is a power of two, the total number of unpaired primes is at most
\begin{align*}
 \varphi(24t)=8t\ll B
 =o\left(\frac{Y}{\log Y}\right),
\end{align*}
where we have used $Y=B^3$ and $t<B$.
The last estimate holds uniformly in $t$ since
$B>2^{-3/5}X^{1/6}$. Consequently, we obtain
$\gg Y/\log Y$ disjoint pairs of primes $p<r$
satisfying
\begin{align*}
 Z<p<r\le Y,\quad p\equiv r\pmod{24t}.
\end{align*}

Fix a residue class $a\bmod t$. By
Proposition~\ref{prop-pairs}, each pair $(p,r)$ gives at least
$B/(16t)$ distinct columns $m$ for which the two indices $\frac{pm+k}{24}$ and $\frac{rm+k}{24}$ are both congruent to $a$ modulo $t$ and the corresponding
values of $p_k$ have opposite parities.

We claim that all the indices obtained in this way are
distinct and less than $X$. Indeed, each such index is of
the form $n=(\ell m+k)/24$, where $\ell\in\{p,r\}$ and
$1\le m\le Z<\ell$. Hence
\begin{align*}
 n\le\frac{YZ+k}{24}
   \le\frac{X+k}{24}<X
\end{align*}
for sufficiently large $X$. Moreover, since
$24n-k=\ell m$ and $m\le Z<\ell$, the prime $\ell$ is
the unique prime factor of $24n-k$ exceeding $Z$.
Thus $n$ uniquely determines both $\ell$ and $m$.
Since the prime pairs are disjoint, no index is counted
more than once.

Consequently, for $i=0,1$, we obtain
\begin{align*}
 N_{i,k}(X;a,t)
 \gg \frac{Y}{\log Y}\cdot\frac{B}{t}
  =\frac{B^4}{t\log Y} \gg_k \frac{X^{4/5}}{t^{9/5}\log X},
\end{align*}
where the last estimate follows from
$B\asymp_k(X/t)^{1/5}$ and $\log Y\le\log X$.

(2) Finally we discuss the case of general $k$. Let $k=du$, where $d$ is a power of two and $u$ is odd. Let $g=\gcd(d,t)$ and suppose that $g\mid a$. Since $\gcd(d/g,t/g)=1$, the congruence $dm\equiv a\pmod t$ is equivalent to $m\equiv b\pmod{t/g}$ for some uniquely determined residue class $b$ modulo
$t/g$.

Restricting the count to indices of the form $n=dm$ and using \eqref{eq-frob}, we obtain, for $i=0,1$,
\begin{align*}
 N_{i,k}(X;a,t)
 \ge N_{i,u}(X/d;b,t/g).
\end{align*}

Since $u$ is odd, we have $\delta_k=d^{-1/6}\delta_u$.
Thus
\begin{align*}
 \frac{t}{g}\le t\le\delta_k X^{1/6}
 =\delta_u (X/d)^{1/6}.
\end{align*}
As $t/g$ is a power of two, the odd case gives
\begin{align*}
 N_{i,k}(X;a,t)
 \gg_u \frac{(X/d)^{4/5}}{(t/g)^{9/5}\log(X/d)}
 \gg_k \frac{X^{4/5}}{t^{9/5}\log X},
\end{align*}
where the last bound follows from $t/g\le t$ and the fact that $d$ and $u$ depend only on $k$. This proves \eqref{eq-dyadic}.
\end{proof}

\begin{proof}[Proof of Theorem~\ref{thm-main}]
Taking $t=d$ and $a=0$ in \eqref{eq-dyadic}, we obtain
\begin{align*}
 \min_{i\in\{0,1\}}N_{i,k}(X;0,d)
 \gg_k\frac{X^{4/5}}{d^{9/5}\log X}
 \gg_k\frac{X^{4/5}}{\log X},
\end{align*}
since $d$ depends only on $k$ and hence
$d\le\delta_k X^{1/6}$ for all sufficiently large $X$.
This proves \eqref{eq-parities}.

Moreover, by \eqref{eq-frob}, $p_k(n)$ is even whenever
$d\nmid n$. Consequently,
\begin{align*}
 N_{0,k}(X)
 &=\lceil X\rceil-\lceil X/d\rceil+N_{0,k}(X;0,d)\\
 &\ge \left(1-\frac1d\right)X-1+N_{0,k}(X;0,d).
\end{align*}
It is now clear that \eqref{eq-even} follows from \eqref{eq-parities} after decreasing the implied constant.
\end{proof}

\subsection*{Acknowledgements}
This work was supported by the National Key R\&D Program of China (Grant No.\ 2024YFA1014500). 

\subsection*{Declaration of AI use}
GPT-6, 6.2 and 6.3 Astra were used to assist in exploring possible proof strategies and writing. All AI-assisted arguments and suggestions were independently verified and revised as necessary by the author, who takes full responsibility for the content of the article.


\begin{thebibliography}{99}
\bibitem{Ahlgren} S. Ahlgren, Distribution of parity of the partition function in arithmetic progressions, Indag. Math. (N.S.) 10 (1999), 173--181.

\bibitem{Andrews-book} G.~E. Andrews, The Theory of Partitions, Encyclopedia of Mathematics and its Applications, vol.~2, Addison-Wesley, 1976.

\bibitem{BGS} J. Bella\"iche, B. Green and K. Soundararajan, Nonzero coefficients of half-integral weight modular forms mod $\ell$, Res. Math. Sci. 5 (2018), Paper No.~6.

\bibitem{BN} J. Bella\"iche and J.-L. Nicolas, Parit\'e des
coefficients de formes modulaires, Ramanujan J.
40 (2016), 1--44.


\bibitem{BYZ} B.~C. Berndt, A.~J. Yee and A. Zaharescu, On the parity of partition functions, Internat. J. Math. 14 (2003), 437--459.

\bibitem{Chen2021} S.-C. Chen, On the density of the odd values of the partition function and the $t$-multipartition function, J. Number Theory 225 (2021), 198--213.


\bibitem{JKZ} S.~D. Judge, W.~J. Keith and F. Zanello, On the density of the odd values of the partition function, Ann. Comb. 22 (2018), 583--600.

\bibitem{JZ} S. D. Judge and  F. Zanello, On the density of the odd values of the partition function, II: An infinite conjectural framework, J. Number Theory 188 (2018), 357--370.

\bibitem{Kolberg} O. Kolberg, Note on the parity of the partition functions, Math. Scand. 7 (1959), 377--378.


\bibitem{MacMahon} P.A. MacMahon, The Parity of $p(n)$, the number of partitions of $n$ when $n\leq 1000$, J. London Math. Soc., s1-1 (4) (1926), 225--226. 


\bibitem{Milne-ft} J.~S. Milne, Fields and Galois Theory, version~5.10, 2022.

\bibitem{Mirsky} L. Mirsky, The distribution of values of the partition function in residue classes, J. Math. Anal. Appl. 93 (1983), 593--598.

\bibitem{Nicolas} J.-L. Nicolas, Valeurs impaires de la fonction de partition $p(n)$, Int. J. Number Theory 2 (2006), 469--487.

\bibitem{NS} J.-L. Nicolas and A. S\'ark\"ozy, On the parity of partition functions, Illinois J. Math. 39 (1995), 586--597.

\bibitem{NRS} J.-L. Nicolas, I.~Z. Ruzsa and A. S\'ark\"ozy, On the parity of additive representation functions, with an appendix by J.-P. Serre, J. Number Theory 73 (1998), 292--317. 

\bibitem{Ono1996} K. Ono, Parity of the partition function in arithmetic progressions, J. Reine Angew. Math. 472 (1996), 1--15. 

\bibitem{Ono-book} K. Ono, The Web of Modularity: Arithmetic of the Coefficients of Modular Forms and $q$-Series,  Providence, RI: American Mathematical Society, 2004.


\bibitem{Ono2010} K. Ono, Parity of the partition function, Adv. Math. 225 (2010), 349--366.

\bibitem{Ono2026} K. Ono, Prescribing the parity of partition numbers, arXiv:2612.23506.


\bibitem{OS} K. Ono and A. Swaminathan, Parity of the partition function in quadratic progressions, with an appendix by Q.-Y. Zheng, preprint, arXiv:2509.09553v4.

\bibitem{Parkin-Shanks}
T.~R. Parkin and D. Shanks, On the
distribution of parity in the partition function, Math. Comp.
21 (1967), 466--480.

\bibitem{Atiyah-MacDonald}
M.~F. Atiyah and I.~G. Macdonald,
Introduction to Commutative Algebra,
Addison-Wesley, Reading, MA, 1969.


\bibitem{Wang}
L. Wang, New lower bounds for even and odd values of the partition function, Res. Math. Sci. 14 (2027), Art No.~1.

\bibitem{Zanello}
F. Zanello, Deducing the positive odd density of $p(n)$ from that of a multipartition function: An unconditional proof, J. Number Theory 229 (2021), 277--281.

\end{thebibliography}
\end{document}